\documentclass[11pt]{article}
\usepackage{geometry}                	
\usepackage{amssymb}
\usepackage{amsmath}
\usepackage{graphicx}
\usepackage{xcolor}
\usepackage{hyperref}
\usepackage{xurl}
\usepackage{tabularray}
\UseTblrLibrary{amsmath}

\def\Ee{{\Bbb E}} %% Euclidean space
\def\Z{{\Bbb Z}} %% The integers
\def\N{{\Bbb N}} %% The naturals
\def\Re{{\Bbb R}} % The reals
\def\Rr{{\Re}}
\def\Zz{{\Bbb Z}} % The reals

\def\n{{ n}}      % our dimension

\def\En{{\Ee^\n}}  %% n-d euclidean space

\def\vect#1{\overline{ #1}} %%notation for vectors

\def\sign{\textrm{sign}}

\def\Rn{{R_n}}        % a group of reflections
\def\Rns{{R_n^*}}
\def\Rns{{\mathcal C}}
\def\isom{{ \mbox {\em Isom}}{(\En)}}  % isometries
\def\Ss{{S}}
\def\Sn{{S_n}}          % symmetric group; acts on coords
\def\An{{A_n}}

\def\L{{ L}}            % The L-tile
\def\LLl{{L}}
\def\Ln{{{L}}}   % The n-dimensional L-tile

\def\claudeinsight#1{{}}
\def\Cc{{\mathcal C}}

\def\Hn{{H^n}}      % the n-cube

\def\r{{r}}                % element of {\pm}
\def\int#1{{\mbox{\em int}}(#1)} %interior

\def\Ll{{\mathcal L}}

\newtheorem{thm}{Theorem }[section]
\newtheorem{lem}[thm]{Lemma}
\newtheorem{prop}[thm]{Proposition}
\newtheorem{cor}[thm]{Corollary}

\newenvironment{proof}{\medskip \par \noindent {\bf Proof}\ } 
	 {\hfill {\vbox{\hrule\hbox{\vrule 
	 height6pt\hskip6pt\vrule}\hrule}} \medskip \par}

\def\ddefine{\bf}              % defining terms

\def\vp{\vspace{3ex}}

\begin{document}

\title{Strongly aperiodic monotiles\\ in each odd prime dimension of Euclidean space}
\author{Chaim 
Goodman-Strauss \\ National Museum of Mathematics\\chaimgoodmanstrauss@gmail.com}
 
\date{}
\maketitle

\begin{abstract} We construct strongly aperiodic monotiles in each odd prime higher dimensional Euclidean space, generalizing  the recently announced three-dimensional Chair44 monotile. These tiles are relatively simple.\end{abstract}

\vp

A monotile, in any meaningful ambient space, is a shape that can be used to form tessellations: congruent copies of the shape cover the space without gaps and without overlapping interiors. 

For each odd prime $n$, we give a relatively simple construction of strongly aperiodic monotiles in $\En$: Copies of any one of these of these shapes can be used to form  tessellations of   $\En$, but cannot form tessellations with any infinite cyclic symmetry whatsoever. 

Monotiles have had a good run recently with several notable results: In 2023 we saw continuous family of aperiodic monotiles in the plane~\cite{smithetal1} and a planar aperiodic monotile that does not require reflections to tessellate~\cite{smithetal2}.

In the form of weakly aperiodic translation monotiles --- shapes that can tessellate using only translated copies, but never in a way with a full-rank lattice of symmetries ---  that same year Greenberg and Tao gave counterexamples to the Periodic Tiling Conjecture~\cite{greenfeld_tao} in high dimensions, which OpenAI reduced to three dimensions~\cite{openai_monotile}. In two dimensions  the Periodic Tiling Conjecture has been proven in $\Rr$, in $\Zz^2$, and in the plane under a variety of reasonable constraints, most recently axis-parallel polygonal sets~\cite{greenfeld26}. It remains open whether there is a polygonal aperiodic translation monotile in $\Ee^2$ (where weak and strong aperiodicity coincide by~\cite[Thm 3.7.1]{grsh}).  For more context and background we refer the reader to any of these references and their extensive bibliographies. 

 The  tiles we construct here are generalizations of the Chair44 strongly aperiodic monotile, which Tsiokos discovered using an LLM, setting off further exploration and development~\cite{flicker,  gs_chair44, ioannis}. Hu has announced an LLM-generated generalization of the Chair44 to all higher dimensions~\cite{hu}. Here we give a comparatively simple construction in odd prime dimensions. 

These monotiles are shown to be aperiodic by what we can call ``Berger's Method", following his landmark construction first known aperiodic set~\cite{berger}. The plan is to use a shape that is a ``rep-tile", like the one  shown in Figure~\ref{L3}. Copies of the monotile can be placed to form a larger copy of its shape, a supertile, by a ``rep-tile rule". Iterating this rule, we find that  supertiles can be placed for form into larger supertiles still, and so on ad infinitum. This implies the existence of  ``hierarchical tilings'', in which each tile lies within an infinite hierarchy of supertiles. As we show in Lemma~\ref{lemnonper} any of these such hierarchical tiling is weakly non-periodic --- there is no infinite cyclic action that could preserve it. 

\vp

The unmarked shape is not itself aperiodic; it can form periodic tilings infinitely many ways. But by specially marking the shape, which we may do by pulling out or pushing in bumps and knobs~\cite{gs_ltile}, we obtain a monotile that can {\em only} fit together in just the way that the tiles do in the non-periodic hierarchical pattern. We show that the marked tile ``enforces"  the rep-tile substitution rule, or that the marked tilings are sophic to the unmarked hierarchical tilings, and conclude that the  marked shape is a strongly aperiodic monotile. 

In fact, these tiles are somewhat stronger: they are sophic to the substitution tilings defined by the rep-tile substitution rule, but we do not address this further here.

\vp

The rep-tile rule underneath the Chair44, which we describe in detail shortly, generalizes, and was the basis for constructions of strongly aperiodic pairs of tiles in all dimensions $n\ge 2$~\cite{gssmall, gsen}. With the example of the Chair44, we naturally ask for strongly aperiodic monotiles. Below we are able to extract some features of the Chair44 and provide a strongly aperiodic monotile to all odd prime dimensions.% There is flexibility in the construction, as a function of dimension, we can produce more than exponentially many combinatorially distinct strongly aperiodic monotiles  --- however in each dimension they all enforce the same underlying rep-tile rule and and the tilings they admit are all sophic to the same underlying hierarchical tilings. 

\section{The $\n$-dimensional $\L$-tilings}\label{sect1}

  We take much of the following directly from~\cite{gsen}. Our setting is $\n$-dimensional Euclidean space $\En$ with isometries $\isom$.  In Section~\ref{sect2} we will presume that our dimension $\n$ will be an odd prime. We use 
  some fixed orthonormal coordinate system, denoting the $i$th coordinate of any $\vect x\in\En$ as $x_i$, writing $\vect x = 
(x_{1},\ldots,x_{n})$. For $c\in\Re$, we may take $\vect c = (c,\ldots,c)$.  

The $\n$-dimensional unit  hypercube is $\Hn := [-1,1]^{\n}$.  
Let $\Rn\subset \isom$ be the set of reflections that preserve the 
coordinate axes. We can identify $\Rn$ with the $2^n$ points $\{-1,1\}^n$, letting $\rho=(\rho_1,...,\rho_n)$ act by  $(\rho (\vect x))_i := r_i x_i$. 

\vp
Our {\ddefine$\n$-dimensional L-tile} $\Ln$ is the set of points:
$$\Ln:=\bigcup_{
\vect \r\in\Rn\setminus\{\vect 1\}}\frac{1}{2}(\Hn + \vect \r \vect 
1)$$
In other words, the 
$\n$-cube is halved on each edge, producing $2^\n$ smaller $\n$-cubes.  
We remove one and let the $\n$-dimensional L-tile simply consist of 
$2^\n-1$ of these smaller cubes.

Permutations $\sigma:\{1,...,n\}\to \{1,...,n\}$ in the symmetric group $\Sn$ act on $\En$ in the natural manner: $\sigma(x)_i = x_{\sigma(i)}$.
Note that $\Sn$ is the largest subgroup of $\isom$ leaving the $L$-tile invariant.
Reading our actions from right to left, the group $\Rn\Sn$ serves the same role for $\Hn$; and each of its elements may be written  uniquely  in the form, $\rho\sigma$, $\rho\in\Rn$, $\sigma\in\Sn$. That would be so whichever way we write our actions: We take the convention that  actions are composed  right to left,  $\rho\sigma$ acting by $(\rho\sigma)(x)=\rho(\sigma(x))$.

The orientation-preserving members of $\Sn$ are of course its even permutations, $\An$. 
In the next section, we will let  $S_{n-1}\subset S_n$ act on $\En$ by fixing its last coordinate and permuting the other $(n-1)$ of them. We take $A_{n-1}\subset S_{n-1}$ to be the even, orientation-preserving permutations of these coordinates, and $O_{n-1}=S_{n-1}\setminus A_{n-1}$ to be the rest. Let $C_n$ be the set of cyclic permutations on the $n$-coordinates of our space taken in the order that we've written them. For any group $G$ permuting the coordinate axes let $\pm G$ be $<G,\vect x\leftrightarrow - \vect x>$. For any of these, let $\vect 1$ denote the identity as it does in $\Rn$.

%Let $\On$ be the subgroup of orientation-preserving members of $\Rn\Sn$. Considering a reflection in $\rho\in\Rn$ to be even or odd depending on how many coordinates it reverses, a motion $\rho\sigma\in\Rn\Sn$ is  in $\On$ if and only if $\rho$ and $\sigma$ are both even or are both odd. 
Considering a reflection in $\rho\in\Rn$ to be even or odd depending on how many coordinates it reverses, a motion $\rho\sigma\in\Rn\Sn$ is  orientation-preserving if and only if $\rho$ and $\sigma$ are both even or are both odd.

\vp

A {\ddefine patch} of L-tiles is some 
$\{g\Ln\}_{g\in\cal G}$ where ${\cal 
G}\subset\isom$ and for any distinct pair of $g,g'\in {\cal G}$, we have 
$\int{g\Ln}\cap\int{g'\Ln}=\emptyset$.  A 
{\ddefine tiling} is a patch covering all of $\En$.

\begin{figure}[htbp]
\centerline{
\includegraphics{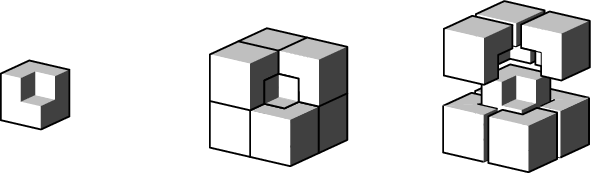}}
\caption{A tile and supertile.}\label{L3}
\end{figure}

To divide the $\n$-dimensional L-tile into $2^\n-1$ { outer} 
L-tiles and one { central} L-tile we halve each smaller cube on 
each of its edges to produce $2^\n$ still smaller $\n$-cubes.  The 
$2^\n-1$ of these not incident to the center of the original cube are 
fashioned into one { outer} L-tile. 
This leaves one left over cube from each of the $2^\n-1$ cubes in the original
L-tile.  Together these form one { central} L-tile.  The three 
dimensional  L-tile is 
illustrated in figure
\ref {L3}.  
Iterating this process, as we'll discuss below, we can construct non-periodic hierarchical tilings of all of $\En$.

In order to specify how a tile is placed into a tessellation, we need the specific isometry that puts it into place. We can apply any symmetry of the tile itself, before we move it, and up to that equivalence, there really is only one way to place the L-tiles into the supertile in the figure. 

In Section~\ref{sect2} we'll design tiles that have less symmetry, for which it matters how they are arranged, giving many rep-tile substitution rules that are inequivalent, at least with respect to those marked tiles.  We'll have to be careful to  accounting for the possible symmetries of the underlying tile when defining our $L$-tile substitution rules.

 For any $\vect{\sigma}=(\sigma_\rho)_{\rho \in \Rn}\in \Sn^\Rn$, we define 
 a {\ddefine rep-tile  rule} $S_{\vect{\sigma}}$, which  acts on the space of 
 patches of L-tiles:

$$
S_{\vect{\sigma}}(\Ln) := \{\sigma_{\vect{1}}\Ln\} \cup \{\ \rho(\sigma_\rho\Ln -  \vect
{1}) \textrm{, such that }
 \rho\in \Rn ,\vect\rho\neq-\vect 1\}$$
which we may iterate as
$$S_{\vect\sigma}(\{gL\}_g):=\cup_g 2g(S_{\vect\sigma}(L)/2)$$
defining higher-level supertiles $(S_{\vect\sigma})^k(L)$.
The support of  $(S_{\vect{\sigma}})^k(\Ln)$ is $2^k\Ln$. 

\vp

 The coordinates of $\vect{\sigma}$, which are measured in $\Rn$,  orient each L-tile before moving it to its place in the substitution rule.  Because $\Sn$ is the symmetry of an unmarked $L$-tile, any of these
these substitution rules produce the same geometric result --- for  any $\vect{\sigma},\vect{\sigma}'\in \Sn^\Rn$,  as sets  of sets of points (patches of tiles),  $(S_{\vect{\sigma}})^k(L)=(S_{\vect{\sigma}}')^k(L)$ --- and for unmarked L-tiles, these  represent the same rep-tile substitution rule in that sense. 
For marked tiles, different rules will  give differently marked supertiles and can be considered to be genuinely distinct. We'll take this up in Section~\ref{sect2}. 

\vp For an L-tile substitution rule $S$   
a tiling $\tau$ is  {\ddefine hierarchical} if for every tile $t$ within it there is a nested hierarchy of supertiles $\{t\}\subset g_1\sigma(t_1)\subset...\subset g_n\sigma^k(t_k)\subset...\subset \tau$. A tiling $\tau$ is a {\ddefine substitution} tiling  if and only if 
for any bounded patch $\displaystyle  
\{g\Ln\}_{g\in{\cal G}}$ within $\tau$  there exists a $h\in\isom$ and $k\in \N$ such 
that $\{hg\Ln\}_{g\in{\cal G}}\subseteq S^{k}(\Ln)$.

A tiling $\tau$ is a substitution tiling
if and only if everywhere, at all scales, it looks like an ``infinite-level-supertile". In hierarchical tilings there may be  ``infinite-fault-lines" or slippage between two such infinite-level supertiles. Clearly every substitution tiling is hierarchical. 

For a given substitution rule $S$ let $\Sigma(S)$ be the set of hierarchical  tilings. 

Because there are supertiles of every size, there exist hierarchical tilings and substitution tilings. (Theorem 3.8.1 in \cite{grsh} assures us that the existence of supertiles of all higher levels is enough, but these tilings can be created explicitly quite easily.)  

\vp

\begin{lem} \label{lemnonper} For any hierarchical tiling $\tau$  in $\Sigma(S)$, for any 
isometry $h\in\isom$ such that $h$ generates an infinite cyclic group 
of isometries, $g\tau\neq \tau$.
\end{lem}

\begin{proof}
First, since $\Sigma(S)\neq\emptyset$, for 
every $\tau\in \Sigma(S)$, $k\in\{0,1,\ldots\}$, there exists 
${\cal G}\subset \isom$ such that $\displaystyle 
\tau=\{ gS^{k}(\Ln)\}_{g\in{\cal G}}$ and that for all 
$g,g'\in{\cal G}$, $\int{gS^{k}(\Ln)}\cap 
\int{g'S^{k}(\Ln)}=\emptyset$.
The lemma 
 will follow quickly from 
the following claim, which we prove by induction on $k$: 

\vp Claim: For any tiling $\tau\in\Sigma(S)$, $k\in\{0,1,\ldots\}$, 
the set ${\cal G}\Ln$ is unique.  That is, if $ \tau=\{ gS^{k}(\Ln)\}_{g\in{\cal 
G}}=\{ hS^{k}(\Ln)\}_{h\in{\cal H}}$ then for all $g\in G$ 
there is an $h\in {\cal H}$ with $gS^{k}(\Ln)=hS^{k}(\Ln)$.

\vp The claim   holds for $k=0$, since $\tau$ is a tiling.
Assume the claim holds for $n=k$, and there exist ${\cal G},{\cal H}$ 
such that $ \tau=\{ gS^{k+1}(\Ln)\}_{g\in{\cal G}}=\{ 
hS^{k+1}(\Ln)\}_{h\in{\cal H}}$.  Suppose there exists $g\in{\cal G}$ such that there 
is no $h\in{\cal H}$ with $gS^{k+1}(\Ln)=hS^{k+1}(\Ln)$.  There must 
be a $h\in{\cal H}$ such that $\int{gS^{k+1}(\Ln)}\cap 
\int{hS^{k+1}(\Ln)}\neq\emptyset$.

Let $g',h'\in \isom$ satisfy, for all $\vect x\in\En$,$2^{k} g'\vect x 
= g 2^{k}\vect x$.

Then since the claim holds for $n=k$, we have that the patches 
$S(\Ln)$ and $(g')^{-1}h'S(\Ln)$ are not the same yet both contain 
some tile $g_{0}\Ln$.  This is a contradiction as can easily be 
verified.

\vp The claim proves the lemma: let $\tau\in\Sigma(S)$, let $h\in\isom$, $<h>\approx \Z$. 
Note that $h$ has no fixed points; in particular, there is an 
$r\in\Re$ such that for all $\vect x\in\En$, $|\vect x - h\vect x|\geq 
r$ and such that there is an $\vect x_{0}\in\En$ with $|\vect x_{0} - 
h\vect x_{0}|=r$. Now there exists a
 $k\in\N$ such that $2^{k}\sqrt n > 
r$.

 For any $gS^{k}\Ln$ in $\tau$ then $h gS^{k}\Ln$ does 
not coincide with with $gS^{k}\Ln$ but must intersect the interior of 
$gS^{k}\Ln$.  By the claim, this patch $hgS^{k}\Ln$ 
cannot lie in $\tau$ and $\tau$ is not invariant under $h$.  \end{proof}

\begin{figure}[h]
\centerline{
\includegraphics{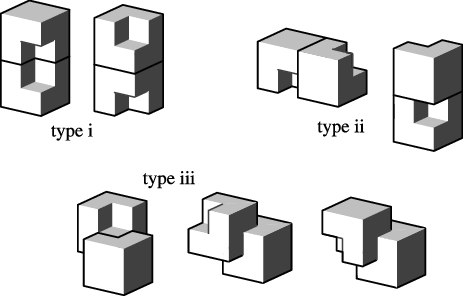}}
\caption{Typical pairs of adjacent $\LLl_{3}$-tiles in $S^{k}(\LLl_{3})$.}
\label{adj}
\end{figure}

The following lemma will prove useful. 
The pairs in Figure~\ref{adj} are of the form $h \Ln$, 
$hg'\Ln$ where $g'$ is of type (i), (ii) or (iii) as indicated.

\begin{lem}\label{lisom} Let $h g\Ln, h\Ln$ with $h,g\in\isom$ be a distinct pair of tiles in 
$S^{k}(\Ln)$. If $h g\Ln$ and $h\Ln$ meet on some $\n-1$ 
dimensional set, then $g = g'\rho$ where $\rho$ is a permutation of coordinates, and $g'$ is one of the following 
forms:

(i) $g'(\vect x)= (\sigma(-,+,\ldots,+))\vect x + r \sigma (2,0,\ldots,0)$ 
for some $\sigma \in C_n$, $r\in\{+1,-1\}$ (that is $g'$ is a reflection across one of 
the planes $x_{i}=r$);

(ii) $g'(\vect x) = (\sigma(+,-,\ldots,-))\vect x + 
r \sigma(2,0,\ldots,0)$, $r\in\{+1,-1\}$; 

(iii) or $g'(\vect x)=\vect \r \vect x + \vect 1$ for some 
$\vect \r\in\Rn-\{(-,\ldots,-)\}$, or is the inverse of such a map, $g'(\vect x)=\vect \r \vect x - \vect r$.

\end{lem}

We pause for some description of these motions:
 \vp 
 
All of its ``top" $(n-1)$-dimensional facets (the ones for which one  fixed coordinate is $+1$) of an $n$-dimensional L-tile are  themselves $(n-1)$ dimensional L-shaped. The ``bottom" facets (with one fixed coordinate $-1$) are $(n-1)$-dimensional cubes. Deleting the vertex  $-\vect 1$, each of these cubes has an implicit L-shape within it. Together all of these L-shapes (facets or within cube facets) have $\pm C_n$ symmetry.  The adjacencies of Lemma~\ref{lisom}, the requirements of Theorem~\ref{theoremsincetheyfittogether}, may be summarized as: When two marked L-tiles meet, this must be either the inside vertex of one meets an outer or back corner of another; or two L-shaped facets are aligned.

\begin{proof} We show this by induction; an interested reader may verify these claims with  calculations on coordinates.  If $h g\Ln, h\Ln$ are 
distinct tiles in $S(\Ln)$ it is easy to verify that $g'$ is of forms 
(i) or (iii). In the inductive step, let $h g\Ln, h\Ln$ be distinct 
tiles in $S^{k}(\Ln)$. If there exists $h'\in\isom$ such that $h g\Ln, 
h\Ln$ are distinct tiles in $h'S^{k-1}(\Ln)\subset S^{k}(\Ln)$, we are done.
If $h g\Ln, h\Ln$ do not intersect on an $\n-1$ dimensional set, then 
we are done. The only remaining case is that there exist 
$h_{1},h_{2}$ such that $h_{1}S(\Ln),h(\Ln)$ are 
distinct supertiles in (distinct $k-1$-level supertiles in) 
$S^{k}(\Ln)$ that intersect on an $\n-1$ 
dimensional set with  
$h g\Ln$ a tile in $h_{1}S(\Ln)$ and 
$ g\Ln$ a tile in $h_{2}S(\Ln)$. 

Then by the inductive hypotheses, there exists a $g'_{0}$ of one of the 
forms given in the lemma such that $h_{1}^{-1}h_{2}S(\Ln)=g'_{0}S(\Ln)$. 
It is not hard to verify then that composing the possible $g'_{0}$ 
with the maps given in the definition of $S(\Ln)$ again produces a 
map of the appropriate form, and we are done. (More specifically, if 
$g'_{0}$ is of type (i), $g'$ will be of type (i); if $g'_{0}$ is of 
type (iii), $g'$ will be of type (ii) or (iii); and if $g'_{0}$ is of 
type (ii), $g'$ will be of type (i).\end{proof}

\section{The strongly aperiodic monotiles}\label{sect2}

We now construct aperiodic monotiles in each  in each $\Ee^n$ of prime dimension $n\geq 3$. We give increasingly more with each dimension (see Footnote~\ref{note})
 enforcing
 non-mutually locally derivable marked L-tiling substitution systems, all which are sophic to the same underlying unmarked hierarchical $n$-dimensional L-tiling.

For $n=3$, the one marked tile we produce is precisely the Chair44 monotile announced in~\cite{ioannis}, or at least is mutually locally derivable to it. Like that tile, each of our marked L-tiles will be assembled from $2^n$ ``decorated corners", all marked in a congruent way to one another. In Section~\ref{sectcorner} we describe these corners, and in Section~\ref{sectmarkedls} how they are assembled to make a ``marked L-tile". In Section 3 we'll put the pieces together to show these are strongly aperiodic monotiles.

 The monotiles we are constructing will be homochiral, as we'll show in Lemma~\ref{homochiral}. While we build it,  when we  refer to ``copies'', ``congruence", etc. we mean by orientation-preserving isometries only. 

\subsection{Decorated corners}\label{sectcorner}

To construct a template for our decorated corners, we'll begin with a solid cube 
 $[0,1]^n$ and deform its  $(n-1)$-dimensional facets meeting $\vect 0$.  As in the version shown by Felix Flicker in~\cite{flicker},  corresponding to the (unnecessary) ``blue'' marking in~\cite{gs_chair44}, we'll keep one facet untouched, that for which $x_n=0$.

The remaining facets will be deformed, the surface moving inwards or outwards from the coordinate planes. The symmetries of a decorated corner will be the orientation-preserving motions that fix its flat facet (for $n=3$ this is only trivial symmetry).  The orientation-reversing motions that fix this flat facet will invert the height of the markings on the rest of the decorated corner.
 
Any shape formed in this way would do as a  decorated corner so long as the deformation isn't too extreme, 
but for concreteness here is an explicit description  with a flexible parameter, a real valued height function $h$ to form your choice of decoration.

Choose $h$ on a $(n-1)$-dimensional domain  $D:=\{(x_2,...,x_n)  \textrm{ s.t. } 0\leq x_2\leq ...\leq x_{n-1}\leq 1 \textrm{ and } 0\leq x_n\leq 1\}$.  Any $h$ will do, so long as  $|h(x_2,...,x_n)|\leq (1-\epsilon)x_2$ for some $\epsilon>0$ (to keep from conflicting with other copies of this shape within our construction); and $h=0$ wherever  some pair of coordinates agree ($h$ is zero on the boundary of $D$  so that other copies may be fitted together with it).  
Moreover, so that copies of our monotile will fit together as we expect, we must not let $h$ be symmetrical under the symmetries of $D$. There are only three non-trivial ones, namely $s:x_n\leftrightarrow 1-x_n$;  $t:(x_2,...,x_{n-1})\leftrightarrow \vect 1-(x_2,...,x_{n-1})$; and $st=ts$. Because $n$ is odd, $t$ is orientation-preserving but $s$ and $st$ are not. We therefore further require that for some $\vect x,\vect y,\vect z\in D$, $h(s\vect x)\neq -h(\vect x)$; $h(st\vect y)\neq -h(\vect y)$; and  $h(s\vect z)\neq h(\vect z)$.

Take $U$ to be the points $\{(x_1,...,x_n)\}\subset [0,1]^n$ with $x_1\le x_2\le ...\le x_{n-1}$. $U$ is a prism in the $n$th coordinate direction, and together the copies $\Ss_{n-1}(U)$ cover the cube $[0,1]^n$ with non-overlapping interiors. 

We'll create matching pieces $Z$ and $S$ by  deforming the end at $x_1=0$ into graphs of $\pm h$.
That is,  the points  $(x_1,...,x_n)\in\En $ within $Z$ and $S$ all  satisfy $0\le x_2\le ...\le x_n\le 1$. For $Z$, furthermore, we require $h(x_2,...,h_n)\le x_1\le x_2$; and for $S$, $-h(x_2,...,h_n)\le x_1\le x_2$.  Let's call $dZ=\{(x_1,...,x_n) \textrm { s.t. } (x_2,...,x_n)\in D \textrm { and } x_1=h(x_2,...,x_n)\}$ and $dS=(-1,1,...,1)dZ$.

 \vp 
A   {\ddefine decorated corner} is   $$\Cc:= \bigcup A_{n-1}(S) \ \cup\ \bigcup  O_{n-1}(Z)\ $$ or any orientation-preserved copy of $\Cc$.
  Only the symmetry of our decorated corners is important to us and it makes no difference to us what $h$ is specifically.
    
  We'll give some terminology and make some observations in terms of  the prototype $\Cc$; correspondingly these all suitably apply in transformed coordinates to any orientation preserved copy of it. 
  The prototype $\Cc$ has   $A_{n-1}$ symmetry.  Its pieces are simply connected and have pairwise disjoint interiors and roughly cover  $[0,1]^n$. We consider $\vect 0\in\Cc$ to be the actual corner we are decorating (and correspondingly for any decorated corner). We'll refer to its ``facets'' of a decorated corner as corresponding to the coordinate plane facets in  $[0,1]^n$ of $\Cc$. Importantly, we note that every decorated corner has exactly one ``flat'' facet, its undistorted one. In $\Cc$ this is in the plane $x_n=0$. We refer to the upward normal of this facet as the ``flat direction" of the decorated corner $(0,...,0,1)$ in $\Cc$.

 Each of the other $(n-1)$ facets of any decorated corner is partitioned into $(n-2)!/2$ copies of $dZ$ and  $(n-2)!/2$ copies of $dS$. In the prototype $\Cc$, motions in $A_{n-1}$ preserve these families and $O_{n-1}$ swaps them, all preserving the flat facet. Because of the constraints on $h$,  together the graphs $A_{n-1}(dZ)$, $O_{n-1}(dS)$ only meet at their boundaries and form a surface that can be isotoped to $\bigcup(C_n\setminus \{\vect 1\}) ([0,1]^{n-1}\times\{0\})$, that is, the  first $(n-1)$ of the $n$ $(n-1)$-dimensional unit coordinate cubes, the $n$th one being  the flat facet.

\vp We say that two decorated corners {\ddefine match} if and only if they fit together along a facet. 
 Because of the prescribed lack of symmetry in $h$, we can note: 

\begin{lem}
  Suppose two copies of decorated corners meet  facet-to-facet. 
They must then meet the right way around, that is, their tips must coincide. 
 \end{lem}
 
  Any action in $A_{n-1}$  preserves the normal to the flat facet and is orientation-preserving. For each action $\sigma$ in $O_{n-1}$, there is a natural orientation-preserving action $\sigma':x_i\mapsto x_{\sigma(i)}, x_n\mapsto -x_n$, in effect, rotating across the plane $x_n=0$. These lemmas can be verified in coordinates:

 \begin{lem} 
 Let $\alpha,\alpha'\in A_n$, $\sigma\in O_{n-1}$ and $i\in\{1,...,n-1\}$ and consider the two decorated corners $\alpha C$ and $ \sigma  \alpha' C$ which meet along the plane $x_n=0$. 
 If neither $\alpha, \alpha'$ permutes $n$, then the two copies meet  flat-facet to flat-facet, fitting snugly and the decorations match.  If both $\alpha, \alpha'$ permute $n$, 
  each $dZ$ of one exactly fits a complementary a $dS$ and vice-versa and again the decorations match. If one of $\alpha, \alpha'$ permutes $n$ and the other does not, then the two decorated corners do not  match. 
  \end{lem}

\begin{lem}
A  decorated corner will fit together with a copy that has been rotated 
ninety degrees around any fixed $(n-2)$-dimensional plane that is perpendicular to its flat face at $\vect 0$.
  \end{lem}

 \subsection{Marked L-tiles}\label{sectmarkedls}

 Our primary strategy is to design marked L-tiles that we can ensure  may only fit together in the manner of Lemma~\ref{lisom} (Figure~\ref{adj}).  To achieve this,   we'll describe  some formal  conditions in the definition below and in Lemma~\ref{lemmafittogether} we'll show that they work as we wish. 
In Lemma~\ref{markedLtilesexist} we'll show the conditions can actually be satisfied, that there is some marked L-tile at all. %(Indeed there are many of them, but when $n=3$ we find only one, the Chair44.) 
 By arguing directly  just as we found in~\cite{gsen}, in Theorem~\ref{theoremsincetheyfittogether} we find that  these tiles can only form hierarchical L-tilings, concluding that such a marked L-tile is   strongly aperiodic.

Taking inspiration from the Chair44, we assemble our   $n$-dimensional marked L-tile $\Ll$ from $2^n$ decorated corners at $\Rn:=\{(\pm 1)^n\}$. 
Let $\Rns:=\Rn\setminus\{\pm\vect 1\}$, the ``outer" corners of $\Ll$. 

\vp

We  define a {\ddefine marked L-tile} to be any shape that is an orientation-preserved copy of:

 $$\Ll:=
\left(\cup_{\rho\in\Rns} ( \rho\ \sigma_\rho \Cc- \rho)
%\right
)\ \cup (\Cc-\vect1) \cup %\left
([0,1]^n )\right)\setminus \Cc)$$

where each 
$\sigma_\rho$ is in some group $\Pi\subset\Sn$  such that: 
\begin{enumerate}
\item\label{itemtrans} $\Pi$ acts transitively on coordinates. 
\item\label{itempres} Each $\rho \sigma_\rho$ is orientation-preserving.
\item \label{flatok}For any $\pi\in\Pi$, for any $\rho\in\Rns$, $\sigma_{\pi(\rho)}(n)=\pi(\sigma_\rho(n))$.
\item \label{oppok}For each $\rho\in\Rns$, $\sigma_\rho(n)=\sigma_{(-\rho)}(n)$.
\item  \label{canmatch} There is some odd permutation $\omega\in \Pi$ with $\omega^2=\iota$ such that for all $\rho\in\Rns$ with $\rho_n=1$, $\sigma_\rho(n)=\sigma_{\omega\rho}(n)$. 
\item \label{mustmatch}
For every permutation $\omega \in S_{n-1}$ and $r \in \Rr_{n-1}$ so that $\omega r$ is orientation reversing, if $\omega r(\vect 1)\neq \vect 1$ there is some $\rho$ for which $\sigma_{\rho}(n)\neq \sigma_{\omega r}(n)$. 

\end{enumerate}

\vp

Less formally, a decorated L-tile $\Ll=\Ll(\sigma_\Rns)$ is constructed first from
a decorated corner at its ``back" vertex, placing the tip of the decoration at $-\vect 1$. We also scoop out its complement,  placing an inside out decorated corner,  so that  that $\Ll,\Ll+\vect1$ match. 

We parametrize $\Ll$ by the symmetries $\sigma_{\rho}$ that we use to bring each copy of the decorated corner $\Cc$ into place at the outer corners $\rho\in\Rns$.  We'll let $\Pi$ be a group of possible $\sigma_{\rho}$, which we require  (\ref{itemtrans}) can actually move each face to any other and
 (\ref{itempres})
    and preserve orientation. 
    (\ref{flatok}) and (\ref{oppok}) 
 Recall that the facets of an L-tile are $(n-1)$-dimensional L-tiles (if their normal is positive) or cubes (if negative). Removing the vertex 
 $-\vect 1$ we find L-shaped pieces within facets within them. In a decorated L-tile, we find decorated L-shapes in all of its faces. 
We are building our tiles so that these decorated L-shapes together have at least $\Pi$ symmetry. Because this acts transitively on coordinate directions we are able to orient the decorations on the central axes of the tiles as we need to. 
 (\ref{canmatch}) We  require that we {\em can} fit the marked tiles together as we need to; because $\Pi$ acts transitively on the positive and negative coordinate directions, it suffices to check that the decorated L-shape on the $x_n=1$ plane can be fitted to itself, requiring an odd involution $\omega$ (with a flip of the $n$th coordinate axis, this preserves orientation).  Any corners that meet  have the same flat direction. 
   (\ref{mustmatch}) Any tiles that fit at all {\em can only} fit in the way we need.  
    Note that:

%(3) Each decorated corner has a ``flat facet" corresponding to the plane $x_n=0$ of its template $\Cc$, and a ``flat direction", the inward normal to this facet.  We place the decorated corners so that 
%the flat direction of a corner at $\vect x$ has value  in the minority of the $1$s and $(-1)$s among the coordinates $x_i$, which we've denoted $\sign(\rho)$. (We use that $n$ is odd so that $\sign(\rho)=\pm 1$, and $n$ is prime in order to show that we can arrange these arrows consistently with the symmetry of the tile.)  
%
%
%This gives us a kind of gradient away from the equator of each facet, visible along every facet: if it is flat, changing that coordinate from minority to majority is a step away from the equator. If it is not flat, there is a clear pointer along each $dZ$ and $dS$ decoration along its $x_n$ axis (in its local coordinates) --- recall our height $h$ has no symmetry $s$. On any facet, the decorations along its equator all record the direction towards the tip of the L-tile. 
%Thus when two copies of $\Ll$ meet along a facet, then the decorated L-shapes within those facet must have coinciding tips. 
% 

  \begin{lem}\label{lemmadoesntmatter}\label{dontmatter} Suppose two decorated L-tiles differ in their construction only by some $\sigma_{\rho}$, $\sigma_\rho'$ at some $\rho\in\Rns$, but with the same flat coordinate: $\sigma_\rho(n)=\sigma'_\rho(n)$. Then the decorated L-tiles are equal. It suffices to specify a decorated L-tile by its flat coordinate directions at each outer corner in  $\Rns$.  \end{lem}
 
 \vp
Because of the construction:

 \begin{lem}\label{lemmafittogether}\label{homochiral} Should any marked L-tile exist, copies of it can fit together with matching facets in precisely the ways specified in Lemma~\ref{lisom}, and only by orientation-preserving isometries. \end{lem}

We show these exist:
  
\begin{lem}\label{markedLtilesexist}
When the dimension $n$ is an odd prime, we can construct a decorated L-tile.\end{lem}

\begin{proof}
Let $n$ be an odd prime. Let $a$ be any non-residue modulo $n$, that is, for no $k$ is $k^2-a$ a multiple of $n$. \footnote{\label{note}In fact, for each $k$ with $1< k <n/2$, we may freely choose a non-residue $a_k$ to act on those corners that have exactly $k$ coordinates in the minority. In this way, we have $\lfloor n/2-1\rfloor^{\lfloor n/2\rfloor}$ combinatorially distinct aperiodic monotiles in dimension $\En$. They all are sophic to the same underlying unmarked L-substitution. }
This implies that the  map $s_a:x\mapsto ax$ is a cycle on $(n-1)$ coordinates, and so is an odd permutation. Take any group $\Pi\subset\Sn$ that contains $s_a$ and acts transitively on coordinates. 

We define a function $f:\Rns\to\{1,...,n\}$, specifying the flat coordinate directions, that is preserved under $\Pi$:
For each $\rho$, let $\mu(\rho)$ be the indices of the coordinate directions that are in the minority of positive or negative, that is,  $i\in \mu(\rho)$ iff $\rho_i=-\sign(\rho)$, which is $\pm 1$ because $n$ is odd. There are $|\mu(\rho)|=
(n-\Sigma \rho_i)/2$ of these directions in $\rho$.

Define $f(\rho)$ to be the  unique integer value modulo $n$ of $$f(\rho):=(kn+\Sigma(\mu(\rho)))/|\mu(\rho)|,\ \  0\le k<|\mu(\rho)|, $$ a kind of average of the indices in $\mu$. 
This $f$ is well-defined. For each $\rho \in \Rns$, we take $\omega_\rho$ to be any permutation in $A_n$ that takes $n$ to $f(\rho)$, using $f$ to position the flat faces of each outer corner $\rho$.   Consequently, for vertices $\rho$ with $\rho_n=1$, 
$$\begin{+array}{colspec={@{}rl},rowsep=5pt} 
\sigma_\rho(n)=f(\rho) &
= (kn+\Sigma(\mu(\rho)))/\mu(\rho)|\\
&=(k'n+\Sigma(a\mu(\rho)))/a|\mu(\rho)|
\\&=f(\omega\rho)= \sigma_{\omega\rho}(n)
\end{+array}$$ where $k,k'$ are the unique integers $0\le k,k'<|\mu(\rho)|$ for which the expressions are integers. In short,  there is an odd permutation $\omega=s_a$ commutes with $f$. 

In three dimensions this arrangement of flat faces produces the Chair44.

\vp
By construction,  conditions~(\ref{itemtrans}-\ref{canmatch})  must hold. We now turn to condition (\ref{mustmatch}). 
At each outer corner $\rho$ its flat direction points to $(-1)^{|\mu(\rho)|}\sign(\rho)$. Moreover, suppose a decorated  L-shaped facet is normal to the $k$th coordinate direction. Let $\delta=x_k\in\{\pm1\}$. For any corner $\rho$ with its flat direction $\sigma_\rho(n)=k$ in the same direction, the majority of the coordinates of $\rho$ must be $-\delta$ --- all of these occur on the ``tip-side'' of the L-shape. There's at least one of these (namely $x_{j\neq k}=-\delta$). Therefore, if  for some  $\omega \in S_{n-1}$ and $r \in \Rr_{n-1}$ it happens that for every $\sigma_{\rho}(n)= \sigma_{\omega r}(n)$,  $\omega r(\vect 1)=\vect 1$.
\end{proof}

It follows that

\begin{cor} In any tessellation, copies of a marked L-tile may fit together only in the manner of Lemma~\ref{lisom}.\end{cor}

%Finally, we observe:
%\begin{lem} If $n$ is not an odd prime, there is no marked L-tile in $\En$. 
%\end{lem}
%
%Suppose $n$ is composite. Then for each odd permutation $\omega$, let 
%
%there is some coordinate in $\Rns$  and some non-trivial cyclic permutation $\omega$

\section{Tessellations}

\begin{lem}\label{markedfitright}
For any marked L-tile (specified by $\{\sigma_\rho\}_{\rho\in\Rn}$), the  rep-tile substitution  rule $$
S_{\vect{\sigma}}(\Ll) := \{\sigma_{\vect{1}}\Ll\} \cup \{\ \rho(\sigma_\rho\Ll -  \vect
{1}) \textrm{, such that }
 \rho\in \Rn ,\vect\rho\neq-\vect 1\}$$  is well-defined. 
 Therefore supertiles of arbitrary size exist; moreover  the marked L-tiles form tessellations and are monotiles. Note
that any  hierarchical tiling by a marked L-tile is uniquely locally decomposable (is sophic to) to an unmarked L-hierarchical tiling; any  substitution tiling by a marked L-tile is uniquely locally decomposable (is sophic to) to an unmarked L-substitution tiling.
\end{lem}

\begin{proof}
We have constructed the tiles just so that they satisfy the hypotheses in Lemma~\ref{lisom}, the required isometries to form supertiles. There are therefore no obstructions to their existence or to the existence of hierarchical and substitution tilings using the standard arguments of ``compactness" or an appeal to The Extension Theorem 3.8.1~\cite{grsh}. The sophicity is evident in the construction. \end{proof}

 \begin{prop} \label{mainlem}  Fixing a marked L-tile $\Ll$, for any tile $g_0\Ll$ in any tiling $\tau$ by it,   for any $k\in\N$  there is a $g'\in\isom$ 
 such that $g\Ll\in g' 
 S^{k}(\Ll)\subset \tau$. Moreover, $g'f(S^{k}(\Ll))$ is unique.
 \end{prop}
 
 Note that we don't have to worry about preserving orientation --- it is already forced. 
 
 \begin{proof} Let $\tau$ be a tiling of copies of  $\Ll$ and let $g\Ll$ be any tile in $\tau$. We'll call  these copies  $\Ll$-tiles. 
We  induct on $k$. 
 When $k=0$, there is nothing to show: By the definition of $f$ the 
 statement holds.
 
 \vp
 
 So assume the statement is true for fixed $k$. Each $\Ll$-tile lies in a unique image of $S^{k}(\Ln)$.
If two    
 $h(S^{k})(\Ln)$ $hg(S^{k})(\Ln)$ 
 intersect on a $\n-1$ dimensional set. 
 For some  $g'\in\isom$,  $2^{k}g'(\vect x)=g2^{k}(\vect x)$. We claim that  $g'$ must be a type (i), type (ii) or type (iii) isometry of Lemma~\ref{lisom}. 
  By ``deflation'',
  it's sufficient to show that if the proposition holds 
 for $k=0$ then it holds for $k=1$. But this is not too hard:

 Let us define a ``central" $\Ll$-tile to be an $\Ll$-tile 
 that meets the  inside corners of $2^{\n}-1$ other $\Ll$-tiles, one 
 at each of its outside and back corners. 
 Now we will show that every $\Ll$-tile is either a central 
 $\Ll$-tile, or meets the outside corner of a central $\Ll$-tile, and 
 that moreover, the inside corner of a central $\Ll$-tile cannot meet 
 the outside corner of some other central $\Ll$-tile. Once we show 
 this, we are done, since every central $\Ll$-tile thus lies in the 
 center of some image of $S(\Ln)$, and every $\Ll$-tile therefore 
 lies in a unique image of $S(\Ln)$. 
 
 \vp
 So consider a particular tile $g\Ll$  in $\tau$.
 
 First, if any outside corner  $g\r\vect1$, $\r\neq 
 \pm(+,\ldots,+)$ is incident to the inside corner of an 
 $\Ll$-tile, we claim that $g\Ll$ must be a central $\Ll$-tile. 
Note first   that the matching rules force 
 every outside vertex on the same 
 $(\n-1)$-plane containing $\r\vect1$ to be incident to the inside 
 corner of an $\Ll$-tile (since the tile with inside corner at 
 $g\r\vect 1$ precludes the positioning of a tile $gh\Ll$ with $h$ a 
 type (i) or type (ii) isometry such that $gh\Ll$ meets $g\Ll$ on 
 this $\n-1$-plane.) Walking around outside vertices of $g\Ll$ we 
 then have that {\em all} other outside vertices of $g\Ll$ are 
 incident to the inside vertices of $\Ll$-tiles, and in this case our 
 original $g\Ll$ is central.\footnote{Curiously, 
 this is one way this proof fails when $\n=2$. %See \cite {GS.small}
} 
 
So now we suppose that no outside corner $g\r\vect1$, $\r\neq 
 \pm(+,\ldots,+)$ is incident to the inside corner of an 
 $\Ll$-tile. We will show that the inside corner of $g\Ll$ is 
 incident to the outside corner of a central tile. The inside corner 
 of $g\Ll$ is incident to the outside corner of {\em some} tile $h\Ll$; 
 if this outside corner is not $h(-\vect 1)$ then we are done by 
 the above paragraph. So suppose this outside corner is $h(-\vect 1)$ 
 and thus $h\Ll=h'\Ll$ where $h'(\vect x)= g(\vect x+\vect 1)$. Now 
 consider any outside corner $h'\r\vect1$, $\r\neq 
 \pm(+,\ldots,+)$; suppose $h'h_{2}\Ll$ meets $h'\Ll$ on $(\n-1)$ 
 dimensional set in the  
 $\n-1$-plane containing  both $h'(-\vect 1)$ and $h'\r\vect 1$. 
 Then $h_{2}$ cannot be a type (i) or (ii) isometry and so the inside 
 vertex of $h_{2}\Ll$ must meet an outside vertex of $h'\Ll$. In this 
 way, we can find that $h\Ll$ is a central $\Ll$-tile.
 
 Finally, note that there is simply not enough room for the inside 
 vertex of one central $\Ll$-tile to meet the outside corner of 
 another central $\Ll$-tile.
\end{proof}

\begin{thm} \label{theoremsincetheyfittogether} In any tiling of $\En$ by copies of a marked L-tile $L'$ with substitution rule $S'$, each copy lies within a unique infinite hierarchy of of supertiles, $g_0L'\in g_1S'L'\subset g_2 (S')^2(L')\subset...$. Consequently every tiling is sophic to an L-hierarchical  tiling, and is therefore non-periodic. 
\end{thm}

\begin{proof} This is a consequence of Lemmas~\ref{lemnonper} and~\ref{markedfitright}.\end{proof}

\begin{cor} Any marked L-tile is a strongly aperiodic monotile in $\En$.
\end{cor}

\section{Acknowledgments}  In the construction of Lemma~\ref{markedLtilesexist},
Claude Fable 5  gave the essential example of $f$ for $n=5$, proposed the maps we call $s_a$,  and cleaned up some of the framework in the definition of marked L-tiles. This draft   has not been copy-edited or otherwise edited by LLM. Thanks to Xinyu Hu for prodding me along with their preprint~\cite{hu}.  No funding supported this research.

\end{document}